\documentclass{article}
\usepackage{graphicx,amssymb,amsmath,amsthm,wasysym} \usepackage[colorinlistoftodos]{todonotes}

\usepackage{tikz}
\usepackage{tikz-cd}
\usepackage{enumerate}
\usepackage{enumitem}
\usepackage[all]{xy}
\usepackage{comment}
\usetikzlibrary{positioning}

\usepackage{caption}

\usepackage{hyperref}

\DeclareCaptionLabelFormat{smallcaps}{\textsc{#1}~#2}
\newtheorem{thm}{Theorem}[section]  
\newtheorem{prop}[thm]{Proposition}
\newtheorem{lem}[thm]{Lemma}
\newtheorem{cor}[thm]{Corollary}
\theoremstyle{definition}
\newtheorem{rem}[thm]{Remark}
\newtheorem{exms}[thm]{Example}

\newtheorem{defn}[thm]{Definition}

\title{Normalizers in the semi-abelian variety of Heyting semilattices}
\author{Danielle Kleyn}
\date{}

\newcommand{\HSL}{\mathsf{HSL}}
\newcommand{\ELHSL}{\mathsf{ELHSL}}
\newcommand{\C}{\mathbb{C}}
\newcommand{\V}{\mathcal{V}}
\newcommand{\Grp}{\mathrm{Grp}}

\begin{document}

\maketitle

\begin{abstract}
It is known that the variety of Heyting semilattices does not admit all normalizers. In this article, we characterise the subvarieties of Heyting semilattices that do admit normalizers. In particular, we prove that the subvariety of Heyting semilattices generated by the chain of length $3$ is the largest subvariety of Heyting semilattices which admit normalizers. Additionally, it is also shown that this subvariety is the largest action accessible subvariety of Heyting semilattices. A formula for the normalizer in the case where it does exist is provided, and it is explained how this formula can be simplified for the subvariety of Heyting semilattices generated by the chain of length $3$. 
\end{abstract}

\section{Introduction}
In the variety $\Grp$ of groups, a subgroup $H$ of a group $G$ can be characterised as normal if the property 
$$\forall g \in G, gHg^{-1} \subseteq H$$ is satisfied. Furthermore, the \emph{normalizer} of a subgroup $H$ of a group $G$ may be described as the largest subgroup $N_G(H)$ of $G$ such that $H$ is normal in $N_G(H)$. The normalizer of any subgroup always exists, and may be presented via the formula 
\begin{equation*} \label{equation: normalizer of groups}
N_G(H) = \{g \in G \mid gH = Hg\}
\end{equation*}
or the formula
\begin{equation*} \label{equation2: normalizer of groups}
N_G(H) = \{g \in G \mid gHg^{-1} \subseteq H \text{ and } g^{-1}Hg \subseteq H\}.
\end{equation*}
The \emph{centralizer} of $H$ may be described as the largest subgroup $C_G(H)$ of $G$ which commutes with $H$ in $G$, which also always exists and may be presented as 
\begin{equation*} \label{equation: centralizer of groups}
C_G(H) = \{g \in G \mid \forall h \in H, gh = hg\}.
\end{equation*}
Recall that a variety $\V$ is pointed if its theory admits a unique constant $0$. A pointed category is one which possesses a zero object. That is, it possesses both an initial object and a terminal object that are isomorphic to each other. Every pointed category possesses an intrinsic notion of normal monomorphism, namely, as a kernel of some morphism. More precisely, a morphism $n:N \to X$ in a pointed category is said to be \emph{normal} if there is a morphism $f:X \to Y$ such that $n$ is the kernel of $f$. In a variety $\V$, a subalgebra $A \subseteq X$ is normal in this sense if and only if $A = \ker (f) = \{x \in X \mid f(x) = 0\}$ for some homomorphism $f:X \to Y$. 

For this reason, the notion of normalizer of a morphism may be formulated within any pointed category: the \emph{normalizer} of a monomorphism $f:X \to Y$ in a pointed category $\C$ (if it exists), is the terminal object in the category of factorizations of $f$ as a normal monomorphism followed by a monomorphism. A pointed category $\C$ has normalizers if the normalizer exists for all monomorphisms $f: X\to Y$ in $\C$. One can refer to \cite{Gray2014Normalizers} for more information on normalizers. 

On the other hand, the definition of centralizer of a monomorphism requires a notion of commuting monomorphism, which is provided to us by the weakly-unital context. Recall that a pointed category with finite products is said to be \emph{weakly-unital} if for any two objects $A,B$ in $\C$ the canonical product inclusions 
\[
A \xrightarrow{(1,0)} A \times B \xleftarrow{(0,1)} B
\]
are jointly epimorphic. Then two morphisms $f:A \to X$ and $g:B \to X$ \emph{commute} if there exists a (necessarily unique) morphism $\rho:A \times B \to X$ satisfying $\rho(1,0) = f$ and $\rho(0,1) = g$. For instance, the variety of groups is weakly unital, and it is easily seen that two morphisms $f,g$ commute in this sense if and only if for all $a \in A$ and $b \in B$ we have $f(a)g(b) =g(b) f(a)$, in which case $\rho(a,b) = f(a)g(b)$. 

In the context of a weakly-unital category $\C$, the \emph{centralizer} of a monomorphism $f: A \to B$ is the terminal object in the category of morphisms commuting with $f$. In the case of groups, if $H$ is a subgroup of a group $G$, then the centralizer of the inclusion $H \hookrightarrow G$ is given by $C_G(H) \hookrightarrow G$. 

As established in \cite{categorical_algebraic_gray_hoefnagel}, the variety of Heyting semilattices has centralizers, but does not have normalizers. However, we show here that we can classify which subvarieties of Heyting semilattices have normalizers. We can also construct a formula for the normalizer of a monomorphism $f: X \to Y$ between Heyting semilattices $X, Y$ in the case where it does exist, and this formula may be simplified even further in certain subvarieties of Heyting semilattices.

The notion of action accessibility is defined in \cite{bourn_janelidze_action_accessible_2009}, and in \cite{categorical_algebraic_gray_hoefnagel} it is shown that the variety of Heyting semilattices is not action accesible. A semi-abelian category $\C$ is said to be action accessible if for each $X \in \C$, the category $\mathsf{SplExt}_\C(X)$ of split extensions with kernel $X$ has enough sub-terminal objects. Along with establishing which subvarieties have normalizers, we show here that we can also establish which subvarieties of Heyting semilattices are action accessible.

\subsection{Preliminaries} 
A \emph{Heyting semilattice} (also called Brouwerian or implicative semilattice) is a meet semilattice $X$ with a top element $1$ equipped with an additional binary operation $\to$ called implication which satisfies 
\[
x \wedge y \leq z \quad \Leftrightarrow \quad x \leq y \to z
\]
for any $x,y,z \in X$. Such a structure may be equivalently presented as an algebraic structure $(X, \wedge, \to, 1)$ satisfying the equations 
\begin{align*}
(x \wedge y) \wedge z &= x \wedge (y \wedge z)\\
x \wedge y &= y\wedge x\\
x \wedge x &= x\\
x \wedge 1 &= x\\
x \to x &= 1, \\
x \wedge (x \to y) &= x \wedge y, \\
x \to (y \wedge z) &= (x \to y) \wedge (x \to z),\\
y \wedge (x \to y) &= y.
\end{align*} Thus, we may consider the variety $\HSL$ of Heyting semilattices.

The following identities can be verified to be true for any Heyting semilattice and will be used throughout this article.
\begin{align*}
x \leq y &\iff x\to y = 1\\
1 \to x &= x\\
x \to (y\to z) & = (x \wedge y) \to z\\
y &\leq x \to y\\ 
x &\leq (x \to y) \to y\\
x \leq y &\implies z \to x \leq z \to y\\
x \leq y &\implies x \to z \geq y \to z
\end{align*}

We recall that a subalgebra $S$ of a Heyting semilattice $X$ is normal if $S = ker(f) = \{x \in X \mid f(x) = 1\}$ for some homomorphism $f:X \to Y$. We state the known characterisations of normal subalgebras in a Heyting semilattice below.

\begin{lem}\label{normal_characterisation}
Let $S$ be a subalgebra of a Heyting semilattice $X$. Then the following statements are equivalent.
\begin{enumerate}[label=(\roman*)]
\item $S$ is normal
\item for all $x \in X$, $(S \to x) \to x \subseteq S$
\item $S$ is upclosed
\end{enumerate}
\end{lem}
\begin{proof}
$(i) \implies (ii).$
Say $S$ is normal in $X$. That is, $S$ is the kernel of some homomorphism $f: X \to Y$. Consider $s \in S$ and $x \in X$. Then we have that 
\[f((s \to x) \to x) = (f(s) \to f(x)) \to f(x) = (1 \to f(x)) \to f(x) = 1\] which implies that $(s \to x) \to x \in S$.\\

$(ii) \implies (iii).$
Assume that the subalgebra $S$ satisfies $(S \to x) \to x \subseteq S$ for all $x \in X$. Consider $s \in S$ and $x \in X$ with $s \leq x$. Then we have that $(s \to x) \to x = 1 \to x = x \in S$ by our assumption. Hence, $S$ is upclosed.\\

$(iii) \implies (i).$
Now, assume that the subalgebra $S$ is upclosed in $X$. As explained in Theorem 3.2 in \cite{nemitz_implicative_semilattices_1965}, we can define a congruence $\theta_S$ on $X$ by $$\theta_S = \{(a, b) \in X^2 \mid (a \to b) \wedge (b \to a) \in S\}.$$ Now if we define the homomorphism $f: X \to X/\theta_S$ as the mapping $x \mapsto [x]_{\theta_S}$, it can be checked that $S = ker(f)$.
\end{proof}

A filter $F$ of a Heyting semilattice $X$ is a subset of $X$ that is upclosed and closed under $\wedge$. Lemma \ref{normal_characterisation} tells us that the normal subalgebras of $X$ are exactly the filters of $X$. In fact, the congruences of $X$ are in a 1-to-1 correspondence with the filters of $X$. For an explanation of this fact, one can refer to \cite{nemitz_implicative_semilattices_1965}.

The subdirectly irreducible Heyting semilattices are those with a smallest proper congruence relation. This corresponds to a Heyting semilattice having a smallest non-trivial filter. As such, it is known (see, for example, \cite{kohler_brouwerian_semilattices} or \cite{NemitzWhaley_varieties_implicative_semilattices}) that we can characterise the subdirectly irreducible Heyting semilattices as those containing an element $m < 1$ with $m \geq x$ for all $x \in X \backslash \{1\}$. That is, a Heyting semilattice $X$ is subdirectly irreducible if and only if $X \backslash \{1\}$ contains a largest element.

The following theorem will be useful in the following section when we want to verify the existence of normalizers for specific types of Heyting semilattices.

\begin{thm}[Bergman's Double Projection Theorem for $\HSL$]\label{bergman_for_hsl}
Let $A, B$ be subalgebras of a product $C_1 \times C_2 \times \cdots \times C_r$ with $r \geq 2, C_1, C_2, \ldots, C_r \in \HSL$. Then $A = B$ if and only if $\pi_{ij}(A) = \pi_{ij}(B)$ for all $i, j \in \{1, 2, \ldots, r\}$.
\end{thm}
\begin{proof}
This follows from Theorem 2.1 in \cite{baker_pixley}. In particular, $\HSL$ admits a near-unanimity ternary term $m$ that we can define as \[m(x, y, z) = ((x \wedge y) \tilde{\vee} (y \wedge z)) \tilde{\vee} (z \wedge x)\] where $\tilde{\vee}$ refers to the pseudo-join which is defined as \[x \tilde{\vee} y = ((x\to y)\to y) \wedge ((y \to x) \to x).\]
\end{proof}

\subsection{Equationally linear Heyting semilattices}
For every natural number $n\in \mathbb{N}^+$, we may consider the chain $\mathbf{C}_n = \{\mathbf{0},\mathbf{1},\dots,\mathbf{n-1}\}$ equipped with the natural ordering. Then $\mathbf{C}_n$ is canonically a Heyting semilattice, where 
\[
x \to y = \begin{cases}
    1 & x \leq y\\
    y & \text{else}
\end{cases}
\]
defines implication.

We call a Heyting semilattice $X$ equationally linear if it is generated by finite chains. We denote by $\ELHSL$ the subvariety of $\HSL$ generated by all finite chains, and we denote by $\ELHSL_n$ the subvariety of $\HSL$ generated by the chain $\mathbf{C}_n$. For further reading on these subvarieties, one can refer to \cite{kohler_brouwerian_semilattices}, \cite{NemitzWhaley_varieties_implicative_semilattices} and \cite{freyd}. There are various known ways which subvarieties of $\ELHSL$ can be classified. We summarise these characterisations below.

\begin{prop}\label{subvarieties_elhsl_characterisation}
Let $\V$ be a subvariety of $\HSL$. Then the following conditions are equivalent.
\begin{enumerate}[label=(\roman*)]
\item $\V \subseteq \ELHSL$
\item $\V = \ELHSL$ or $\V = \ELHSL_n$ for some $n \in \mathbb{N}^+$.
\item $\V \subseteq \V(\mathbf{C})$ where $\mathbf{C}$ is any infinite chain. 
\item $\V \models \varphi \approx 1$ where \[\varphi(x, y, z) = (((x\to y)\to z) \wedge ((y\to x) \to z)) \to z.\]
\item $\mathcal{T} \notin \V$ where $\mathcal{T}$ is the Heyting semilattice shown in \textsc{figure} \ref{figure: T}.
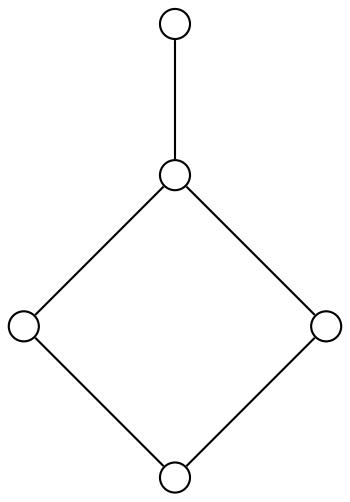
\begin{figure}[h!]
\centering
\begin{tikzpicture}[scale=1, every node/.style={circle, draw, fill=white, inner sep=2pt}]

  \node (1) at (0,2) {};
  \node (c) at (1,0) {};
  \node (a) at (-1,0) {};
  \node (0) at (0,-1) {};
  \node (mu) at (0, 1) {};

  \draw (a) -- (0);
  \draw (0) -- (c);
  \draw (mu) -- (1);
  \draw (mu) -- (a);
  \draw (mu) -- (c);
\end{tikzpicture}
\caption{The algebra $\mathcal{T}$}
\label{figure: T}
\end{figure}
\item All of the subdirectly irreducible members of $\V$ are chains.
\item The join is definable in $\V$, namely as \[x \vee y = ((x \to y) \to y) \wedge ((y \to x) \to x).\]
\end{enumerate}
\end{prop}

\begin{proof}
The following proof uses ideas given in the proofs of Theorem 3.1, Lemma 3.2 and Theorem 3.3 of \cite{NemitzWhaley_varieties_implicative_semilattices}, Lemma 5.2 in \cite{kohler_brouwerian_semilattices}, and the appendix of \cite{freyd}.

$(ii) \implies (i).$ This follows from the definition of $\ELHSL$ and $\ELHSL_n$.

$(i) \implies (iii).$ This follows from the definition of $\ELHSL$ and the fact that any finite chain will be a subchain of $\mathbf{C}$.

$(iii) \implies (iv).$ It can easily be verified that any chain satisfies $\varphi \approx 1$. This means that $\V(\mathbf{C}) \models \varphi \approx 1$, and hence $\V \models \varphi \approx 1$.\\

$(iv) \implies (vii).$ Let $X \in \V$, and let $x$ and $y$ be elements of $X$. Let $x \tilde{\vee} y = ((x\to y) \to y) \wedge ((y \to x) \to x)$. Since $(x \to y) \to y \geq x, y$ and $(y \to x) \to x \geq x, y$, we have that $x \tilde{\vee} y \geq x, y$. Let $z \in X$ be such that $z \geq x, y$. Then we have that \[(x \to y) \to z \geq (x \to y) \to y, \]
and
\[(y \to x) \to z \geq (y \to x) \to x \] so that $\varphi(x, y, z) \leq (x \tilde{\vee} y) \to z$. Since $\varphi \approx 1$, we have that $x \tilde{\vee} y \leq z$. By definition of join, we see that the join of $x$ and $y$ exists and that it is equal to $x \tilde{\vee} y$.\\

$(vii) \implies (v).$ Let $\alpha, \beta \in \mathcal{T}$ be as indicated in \textsc{figure} \ref{figure: T_with_elements}. Then we see that $((\alpha \to \beta) \to \beta) \wedge ((\beta \to \alpha) \to \alpha) = 1$ which is not the join of $\alpha$ and $\beta$ in $\mathcal{T}$. Hence, $\mathcal{T} \notin \V$.
\begin{figure}[h!]
\centering
\begin{tikzpicture}[scale=1, every node/.style={circle, draw, fill=white, inner sep=2pt}, baseline=(current bounding box.north)]
  \node (1) at (0,2) {};
  \node (c) at (1,0) {};
  \node (a) at (-1,0) {};
  \node (0) at (0,-1) {};
  \node (mu) at (0, 1) {};
  \node[above=2pt of 1, draw=none, fill=none] {$1$};
  \node[left=2pt of a, draw=none, fill=none] {$\alpha$};
  \node[right=2pt of c, draw=none, fill=none] {$\beta$};
  \draw (a) -- (0);
  \draw (0) -- (c);
  \draw (mu) -- (1);
  \draw (mu) -- (a);
  \draw (mu) -- (c);
\end{tikzpicture}
\caption{The algebra $\mathcal{T}$}
\label{figure: T_with_elements}
\end{figure}
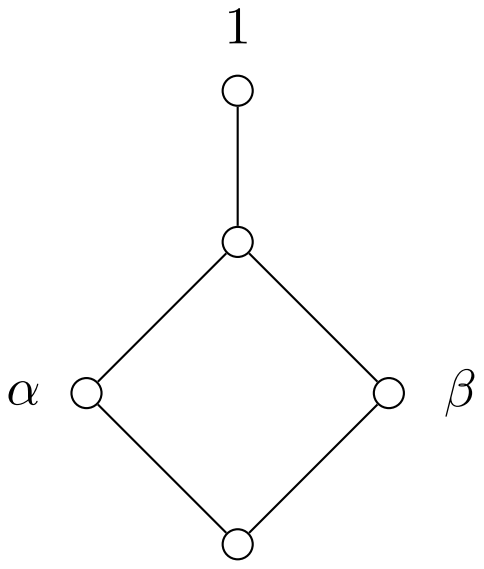

$(v) \implies (vi).$ Say for contradiction there exists a subdirectly irreducible algebra $X$ in $\V$ that is not a chain. This means that there exists two incomparable elements $x, y \in X$. Since $X$ is subdirectly irreducible, $X$ has a largest element $\mu$ in the set $X \backslash \{1\}$. It can then be easily checked that $\{x\to y, y\to x, (x\to y)\wedge (y\to x), \mu, 1\} \cong \mathcal{T}$ so that $\mathcal{T} \in \V$ since $\V$ is closed under subalgebras. However, this is a contradiction.\\

$(vi) \implies (ii).$ Recall that any variety can be generated by its subdirectly irreducible members. If there exists some $m \in \mathbb{N}^+$ such that $\mathbf{C}_m \notin \V$, then it can be seen that $\V = \ELHSL_n$ where $n \in \mathbf{C}_n$ is the size of the largest chain in $\V$. Else, in the case where all finite chains are contained in $\V$, we have that $\ELHSL \subseteq \V$. If all of the subdirectly irreducible members of $\V$ are finite chains, then $\V \subseteq \ELHSL$ since a variety can be generated using its subdirectly irreducible members. This implies that $\V = \ELHSL$.

Now consider when $\V$ contains an infinite chain $\mathbf{C}$. If $\mathbf{C} \notin \ELHSL$, then it means that there is some term equation that is true in $\ELHSL$ that fails in $\mathbf{C}$. Since the term equation has a finite number of elements, this term equation will fail in some finite subchain $\mathbf{C}_n$ of $\mathbf{C}$. Hence, $\mathbf{C}_n \notin \ELHSL$. However, this is a contradiction by the definition of $\ELHSL$, and so we can conclude that $\V \subseteq \ELHSL$, and hence, $\V = \ELHSL$.

\end{proof}

Note that the above characterisations imply that the subdirectly irreducible members of $\ELHSL_n$ are exactly the chains of length $n$ or less.

In what follows, we provide various useful results regarding chains.

\begin{prop}\label{subset_generated_in_chain}
Let $A \subseteq X$ for some Heyting semilattice $X$. If $X$ is a chain and $1 \in A$, then $\overline{A} = A$, where $\overline{A}$ refers to the subalgebra in $X$ generated by the set $A$.
\end{prop}
\begin{proof}
It can easily be verified that $A$ will be closed under $\wedge$ and $\to$.
\end{proof}

\begin{prop}\label{chain_characterisation}
Let $A \subseteq X$ for some Heyting semilattice $X$. If we have that $$\forall x, y \in A, [x\neq y \implies (x\to y, y\to x) \in \{(1, x), (y, 1)\}],$$ then $A \cup \{1\}$ is a chain.
\end{prop}
\begin{proof}
Note that the above condition implies that for all $x, y \in A$, we have $x \geq y$ or $x < y$. Hence, $A \cup \{1\}$ is totally ordered. Furthermore, $A \cup \{1\}$ can be seen to be closed under $\wedge$ and $\to$ so that $A \cup \{1\}$ is a subalgebra of $X$. 
\end{proof}

\begin{prop} \label{lollipop2}
Let $A$ be a subalgebra of $\mathbf{C}_{n_1} \times \mathbf{C}_{n_2}$ for some integers $n_1, n_2 > 1$. Consider $(a_1, a_2) \in A$ with $(a_1, 1) \notin A$.
Then $(\downarrow(a_1, a_2) \cap A) \cup \{(1, 1)\}$ is a chain where $\downarrow(a_1, a_2) = \{x \in \mathbf{C}_{n_1} \times \mathbf{C}_{n_2} \mid x \leq (a_1, a_2)\}$. Furthermore, for all $(x_1, x_2) \in A$, we have that exactly one of the following conditions will be true
\begin{enumerate}[label=(\roman*)]
\item $x_1 < a_1$ and $x_2 < a_2$,
\item $x_1 > a_1$ and $x_2 > a_2$, or
\item $x_1 = a_1$ and $x_2 = a_2$.
\end{enumerate}
\end{prop}
\begin{proof}
Consider $(x_1, x_2), (y_1, y_2) \in (\downarrow(a_1, a_2) \cap A) \cup \{(1, 1)\}$ with $(x_1, x_2) \neq (y_1, y_2)$. If $x_1 > y_1$ and $x_2 \leq y_2$, then we will have that $$(((x_1, x_2) \to (y_1, y_2)) \to (a_1, a_2)) \to (a_1, a_2) = (a_1, 1) \in A$$ which is a contradiction. Similarly, if we have $x_1 \leq y_1$ and $x_2 > y_2$, then 
$$(((y_1, y_2) \to (x_1, x_2)) \to (a_1, a_2)) \to (a_1, a_2) = (a_1, 1) \in A$$ which is once again a contradiction. We can thus deduce that $$((x_1, x_2) \to (y_1, y_2), (y_1, y_2) \to (x_1, x_2)) \in \{((1,1), (x_1, x_2)), ((y_1, y_2), (1, 1))\}$$ so that $(\downarrow(a_1, a_2) \cap A) \cup \{(1, 1)\}$ is a chain by Proposition \ref{chain_characterisation}.\\

For the second part of the proposition statement, consider $(x_1, x_2) \in A$ with $x_1 \geq a_1$ and $x_2 \leq a_2$. If $x_1 > a_1$, then we have that $$(x_1, x_2) \to (a_1, a_2) = (a_1, 1) \in A$$ which is a contradiction. Hence, $x_1 = a_1$. If $x_2 < a_2$, then we would have $$((a_1, a_2)\to (x_1, x_2)) \to (a_1, a_2) = (a_1, 1) \in A$$ which is a contradiction. Hence, $x_2 = a_2$. Now let us consider $(y_1, y_2) \in A$ with $y_1 \leq a_1$ and $y_2 \geq a_2$. If $y_1 < a_1$, then we will have $$(((a_1, a_2) \to (y_1, y_2)) \to (a_1, a_2)) \to (a_1, a_2) = (a_1, 1) \in A$$ which is a contradiction. Hence, $y_1 = a_1$. Now consider when $y_2 > a_2$. Then we have that $$((y_1, y_2) \to (a_1, a_2)) \to (a_1, a_2) = (a_1, 1) \in A$$ which is a contradiction. Hence, $y_2 = a_2$.

This allows us to conclude that exactly one of the conditions described in the proposition statement will be true, since otherwise we would have $(a_1, 1) \in A$ which is a contradiction.
\end{proof}
 
\section{Main results}
In this section we will prove that $\ELHSL_3$ has normalizers, and that it is in fact the largest subvariety of Heyting semilattices that has normalizers. Furthermore, we provide a formula for the normalizer in the case when it does exist. We also show that $\ELHSL_3$ is the largest action accessible subvariety of $\HSL$.

\subsection{Normalizers in $\ELHSL_3$}

Proposition 5.1 from \cite{Gray2014Normalizers} provides a way to characterise when a pointed variety will have normalizers. In the context of Heyting semilattices, this result states that the condition of a subvariety $\V$ of $\HSL$ satisfying the axiom of normality of unions is equivalent to $\V$ having normalizers. The axiom of normality of unions is defined in \cite{Janelidze2005ActionRepresentability} and we restate the definition below.

\begin{defn}[Axiom of normality of unions, definition 6.4 in \cite{Janelidze2005ActionRepresentability}]
A semi-abelian category $\V$ satisfies the axiom of normality of unions when given a commutative square of subobjects
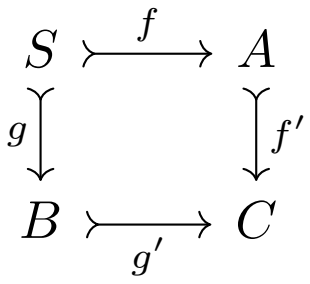
\[
\begin{tikzcd}
S \arrow[r, "f", tail] \arrow[d, "g"', tail] & A \arrow[d, "f^{\prime}", tail] \\
B \arrow[r, "g^{\prime}"', tail]                 & C
\end{tikzcd}
\]

if $S$ is normal in $A$ and $B$, then it is also normal in their union $A \vee B$.
\end{defn}

Note that $\HSL$ is a semi-abelian variety, which is proven in \cite{Johnstone2004}.

To prove that the axiom of normality of unions holds for $\ELHSL_3$, we first consider the case when $C$ is finite. After this, we can verify that it holds for the case where $C$ is not finite.
\begin{thm}\label{normality_of_unions_finite}
Let $C \in \ELHSL_3$ and let $A$ and $B$ be subalgebras of $C$ such that $A \vee B = C$. Let $S$ be a normal subalgebra in $A$ and in $B$. If $C$ is finite, then $S$ is a normal subalgebra in $C$.
\end{thm}
\begin{proof}
Since we are assuming that $C$ is finite, we know that $S$ will also be finite and we can define $s = \bigwedge S$. Since $C \in \ELHSL_3$ and we are assuming $C$ is finite, we know that $C$ can be embedded into a product $\Pi_{i=1}^k X_i$ where $k$ is finite and $X_1, X_2, \ldots, X_k \cong \mathbf{C}_3$. We can do this by using the subdirect representation of $C$ and by recalling that the subdirectly irreducible algebras of $\ELHSL_3$ are exactly $\mathbf{C}_2$ and $\mathbf{C}_3$. Furthermore, we can embed $\mathbf{C}_2$ into $\mathbf{C}_3$.
We will show that $\pi_{ij}(\uparrow s) = \pi_{ij}(S)$ for every double projection mapping $\pi_{ij}: \Pi_{i=1}^k X_i \to X_i \times X_j$, which will allow us to conclude that $S = \uparrow s$ using Bergman's Double Projection Theorem. Here $\uparrow s$ refers to the set $\uparrow s = \{x \in C \mid x \geq s\}$.\\

We will first establish that $\pi_i(S) = \pi_i(\uparrow s)$. Consider $x_i \in \pi_i(C)$ with $x_i \geq \pi_i(s)$. Since $A \vee B  = C$, we have that $x_i \in \pi_i(A \vee B) = \pi_i(A \cup B) = \pi_i(A) \cup \pi_i(B)$ using Proposition \ref{subset_generated_in_chain}. WLOG assume $x_i \in \pi_i(A)$. Let $x = \bigvee \{y \in A \mid \pi_i(y) = x_i\}$. Note that this $x$ exists as $\vee$ is definable in all subvarieties of $\ELHSL$, as explained in Proposition \ref{subvarieties_elhsl_characterisation}, and $A$ is a finite subalgebra. Say $\pi_j(x) < \pi_j(s)$ for some $j \in \{1, 2, \ldots, k\}$. Then $$\pi_{ij}((s\to x) \to x) = (x_i, 1)$$ and $(s \to x) \to x \geq x$ so that by definition of $x$, we must have $\pi_j(x) = 1$. However, this contradicts the fact that $\pi_j(x) < \pi_j(s)$. Hence, $\pi_j(x) \geq \pi_j(s)$ for all $j =1, 2, \ldots, k$ so that $x \in (\uparrow s) \cap A$. Since $S$ is a normal subalgebra of $A$, we have that by Lemma \ref{normal_characterisation}, $S$ is upclosed in $A$, and so $x \in S$. This means that we can conclude that $\pi_i(\uparrow s) \subseteq \pi_i(S)$ and the other subset inclusion follows from the fact that $S \subseteq \uparrow s$.\\

Now we will show that $\pi_{ij}(\uparrow s) \subseteq \pi_{ij}(S)$. First let us consider when $(x_i, 1) \in \pi_{ij}(\uparrow s)$ for $x_i \neq 1$. Once again, let $x = \bigvee \{y\in A \mid \pi_i(y) = x_i\}$. Using a similar argument as before, one can show that $x \in S$. Hence, $x \in B$, and so we can also define $x^{\prime} = \bigvee \{y\in B \mid \pi_i(y) = x_i\}$. Similarly, $x^{\prime} \in S$. By definition of $x$ and $x^{\prime}$, $x \leq x^{\prime}$ and $x^{\prime} \leq x$ so that we can conclude that $x = x^{\prime}$.\\

Assume for contradiction that $\pi_j(x) \neq 1$.  Hence, $(x_i, 1) \notin \pi_{ij}(A) \cup \pi_{ij}(B)$.\\

Let $x_j = \pi_j(x)$. Then by Proposition \ref{lollipop2}, we will have $(\downarrow(x_i, x_j) \cap \pi_{ij}(A)) \cup \{(1, 1)\}$ a chain, and for all $(y_i, y_j) \in \pi_{ij}(A)$, we have that either
\begin{enumerate}
\item $y_i < x_i$ and $y_j < x_j$,
\item $y_i > x_i$ and $y_j > x_j$, or
\item $y_i = x_i$ and $y_j = x_j$. 
\end{enumerate}
It will be similarly so for elements of $\pi_{ij}(B)$.\\

Now we can consider the possible values contained in $\pi_{ij}(A)$ depending on the value of $\pi_{ij}(x)$. \textsc{Figures i-iv} display the possible values of $\pi_{ij}(A)$ depending on the possible values of $\pi_{ij}(x)$. The vertices coloured \textcolor{red}{red} indicate vertices which can definitely not appear in $\pi_{ij}(A)$ (which is deduced by using Proposition \ref{lollipop2}) and the \textbf{black} vertices display the value of $\pi_{ij}(x)$ in each case.

\begin{figure}[h!]
\centering
\begin{tabular}{ccc}

    \begin{tikzpicture}[scale=0.6, every node/.style={circle, draw, inner sep=2pt}]
        \node[fill=red] (a00) at (0,0) {};
        \node[fill=red] (a10) at (1,1) {};
        \node[fill=red] (a20) at (2,2) [label=right:{$(0,1)$}] {};
        
        \node[fill=black] (a01) at (-1,1) {};
        \node[fill=red] (a11) at (0,2) {};
        \node[fill=red] (a21) at (1,3) [label=right:{$(\mu,1)$}] {};
        
        \node[fill=red] (a02) at (-2,2) [] {};
        \node (a12) at (-1,3) [] {};
        \node (a22) at (0,4) [label=right:{$(1,1)$}] {};
        
        \draw (a00) -- (a10) -- (a20);
        \draw (a01) -- (a11) -- (a21);
        \draw (a02) -- (a12) -- (a22);
        \draw (a00) -- (a01) -- (a02);
        \draw (a10) -- (a11) -- (a12);
        \draw (a20) -- (a21) -- (a22);
    \end{tikzpicture}
    &

    \begin{tikzpicture}[scale=0.6, every node/.style={circle, draw, inner sep=2pt}]
        \node (b00) at (0,0) {};
        \node[fill=red] (b10) at (1,1) {};
        \node[fill=red] (b20) at (2,2) [label=right:{$(0,1)$}] {};
        
        \node[fill=red] (b01) at (-1,1) {};
        \node[fill=black] (b11) at (0,2) {};
        \node[fill=red] (b21) at (1,3) [label=right:{$(\mu,1)$}] {};
        
        \node[fill=red] (b02) at (-2,2) [] {};
        \node[fill=red] (b12) at (-1,3) [] {};
        \node (b22) at (0,4) [label=right:{$(1,1)$}] {};
        
        \draw (b00) -- (b10) -- (b20);
        \draw (b01) -- (b11) -- (b21);
        \draw (b02) -- (b12) -- (b22);
        \draw (b00) -- (b01) -- (b02);
        \draw (b10) -- (b11) -- (b12);
        \draw (b20) -- (b21) -- (b22);
    \end{tikzpicture}
    \\
    \textsc{Figure i:} $\pi_{ij}(x) = (\mu, 0)$ & \textsc{Figure ii:} $\pi_{ij}(x) = (\mu, \mu)$
\end{tabular}

\vspace{1em}

\begin{tabular}{ccc}

    \begin{tikzpicture}[scale=0.6, every node/.style={circle, draw, inner sep=2pt}]
        \node[fill=black] (a00) at (0,0) {};
        \node[fill=red] (a10) at (1,1) {};
        \node[fill=red] (a20) at (2,2) [label=right:{$(0,1)$}] {};
        
        \node[fill=red] (a01) at (-1,1) {};
        \node (a11) at (0,2) {};
        \node (a21) at (1,3) [label=right:{$(\mu,1)$}] {};
        
        \node[fill=red] (a02) at (-2,2) [] {};
        \node (a12) at (-1,3) [] {};
        \node (a22) at (0,4) [label=right:{$(1,1)$}] {};
        
        \draw (a00) -- (a10) -- (a20);
        \draw (a01) -- (a11) -- (a21);
        \draw (a02) -- (a12) -- (a22);
        \draw (a00) -- (a01) -- (a02);
        \draw (a10) -- (a11) -- (a12);
        \draw (a20) -- (a21) -- (a22);
    \end{tikzpicture}
    &

    \begin{tikzpicture}[scale=0.6, every node/.style={circle, draw, inner sep=2pt}]
        \node[fill=red] (b00) at (0,0) {};
        \node[fill=black] (b10) at (1,1) {};
        \node[fill=red] (b20) at (2,2) [label=right:{$(0,1)$}] {};
        
        \node[fill=red] (b01) at (-1,1) {};
        \node[fill=red] (b11) at (0,2) {};
        \node (b21) at (1,3) [label=right:{$(\mu,1)$}] {};
        
        \node[fill=red] (b02) at (-2,2) [] {};
        \node[fill=red] (b12) at (-1,3) [] {};
        \node (b22) at (0,4) [label=right:{$(1,1)$}] {};
        
        \draw (b00) -- (b10) -- (b20);
        \draw (b01) -- (b11) -- (b21);
        \draw (b02) -- (b12) -- (b22);
        \draw (b00) -- (b01) -- (b02);
        \draw (b10) -- (b11) -- (b12);
        \draw (b20) -- (b21) -- (b22);
    \end{tikzpicture}
    \\
    \textsc{Figure iii:} $\pi_{ij}(x) = (0, 0)$& \textsc{Figure iv:} $\pi_{ij}(x) = (0, \mu)$ 
\end{tabular}
\end{figure}

We note that the same cases will arise when we consider the possible values of $\pi_{ij}(B)$. This implies that $\pi_{ij}(C)$ will be contained within the subalgebras (indicated in \textcolor{blue}{blue}) in \textsc{figures v-viii} since \[\pi_{ij}(C) = \pi_{ij}(A \vee B) = \pi_{ij}(\overline{A \cup B}) = \overline{\pi_{ij}(A \cup B)} = \overline{(\pi_{ij}(A) \cup \pi_{ij}(B))}.\]

\begin{figure}[h!]
\centering
\begin{tabular}{cc}

    \begin{tikzpicture}[scale=0.6, every node/.style={circle, draw, inner sep=2pt}]
        \node (a00) at (0,0) {};
        \node (a10) at (1,1) {};
        \node (a20) at (2,2) [label=right:{$(0,1)$}] {};
        
        \node[fill=blue] (a01) at (-1,1) {};
        \node (a11) at (0,2) {};
        \node (a21) at (1,3) [label=right:{$(\mu,1)$}] {};
        
        \node (a02) at (-2,2) [] {};
        \node[fill=blue] (a12) at (-1,3) [] {};
        \node[fill=blue] (a22) at (0,4) [label=right:{$(1,1)$}] {};
        
        \draw (a00) -- (a10) -- (a20);
        \draw (a01) -- (a11) -- (a21);
        \draw (a02) -- (a12) -- (a22);
        \draw (a00) -- (a01) -- (a02);
        \draw (a10) -- (a11) -- (a12);
        \draw (a20) -- (a21) -- (a22);
    \end{tikzpicture}
    &

    \begin{tikzpicture}[scale=0.6, every node/.style={circle, draw, inner sep=2pt}]
        \node[fill=blue] (b00) at (0,0) {};
        \node (b10) at (1,1) {};
        \node (b20) at (2,2) [label=right:{$(0,1)$}] {};
        
        \node (b01) at (-1,1) {};
        \node[fill=blue] (b11) at (0,2) {};
        \node (b21) at (1,3) [label=right:{$(\mu,1)$}] {};
        
        \node (b02) at (-2,2) [] {};
        \node(b12) at (-1,3) [] {};
        \node[fill=blue] (b22) at (0,4) [label=right:{$(1,1)$}] {};
        
        \draw (b00) -- (b10) -- (b20);
        \draw (b01) -- (b11) -- (b21);
        \draw (b02) -- (b12) -- (b22);
        \draw (b00) -- (b01) -- (b02);
        \draw (b10) -- (b11) -- (b12);
        \draw (b20) -- (b21) -- (b22);
    \end{tikzpicture}
    \\
    \textsc{Figure v:} $\pi_{ij}(x) = (\mu, 0)$ &  \textsc{Figure vi:} $\pi_{ij}(x) = (\mu, \mu)$ 
\end{tabular}

\vspace{1em}

\begin{tabular}{cc}
 
    \begin{tikzpicture}[scale=0.6, every node/.style={circle, draw, inner sep=2pt}]
        \node[fill=blue] (a00) at (0,0) {};
        \node (a10) at (1,1) {};
        \node (a20) at (2,2) [label=right:{$(0,1)$}] {};
        
        \node (a01) at (-1,1) {};
        \node[fill=blue] (a11) at (0,2) {};
        \node[fill=blue] (a21) at (1,3) [label=right:{$(\mu,1)$}] {};
        
        \node (a02) at (-2,2) [] {};
        \node[fill=blue] (a12) at (-1,3) [] {};
        \node[fill=blue] (a22) at (0,4) [label=right:{$(1,1)$}] {};
        
        \draw (a00) -- (a10) -- (a20);
        \draw (a01) -- (a11) -- (a21);
        \draw (a02) -- (a12) -- (a22);
        \draw (a00) -- (a01) -- (a02);
        \draw (a10) -- (a11) -- (a12);
        \draw (a20) -- (a21) -- (a22);
    \end{tikzpicture}
    &

    \begin{tikzpicture}[scale=0.6, every node/.style={circle, draw, inner sep=2pt}]
        \node (b00) at (0,0) {};
        \node[fill=blue] (b10) at (1,1) {};
        \node (b20) at (2,2) [label=right:{$(0,1)$}] {};
        
        \node (b01) at (-1,1) {};
        \node (b11) at (0,2) {};
        \node[fill=blue] (b21) at (1,3) [label=right:{$(\mu,1)$}] {};
        
        \node (b02) at (-2,2) [] {};
        \node (b12) at (-1,3) [] {};
        \node[fill=blue] (b22) at (0,4) [label=right:{$(1,1)$}] {};
        
        \draw (b00) -- (b10) -- (b20);
        \draw (b01) -- (b11) -- (b21);
        \draw (b02) -- (b12) -- (b22);
        \draw (b00) -- (b01) -- (b02);
        \draw (b10) -- (b11) -- (b12);
        \draw (b20) -- (b21) -- (b22);
    \end{tikzpicture}
    \\
     \textsc{Figure vii:} $\pi_{ij}(x) = (0, 0)$ &  \textsc{Figure viii:} $\pi_{ij}(x) = (0, \mu)$ 
\end{tabular}
\end{figure}

However, we have that $(x_i, 1) \in \pi_{ij}(\uparrow s)$ by our initial assumption, and hence, $(x_i, 1) \in \pi_{ij}(C)$ which is not true in any of the \textsc{figures v-viii}. Hence, we have a contradiction and we can conclude that $(x_i, 1) \in \pi_{ij}(S)$ if $(x_i, 1) \in \pi_{ij}(\uparrow s)$.\\

Now consider when $(x_i, x_j) \in \pi_{ij}(\uparrow s)$ for $x_i, x_j \neq 1$. If $(x_i, 1), (1, x_j) \in \pi_{ij}(\uparrow s)$, then as we have proven above, we will have $(x_i, 1), (1, x_j) \in \pi_{ij}(S)$ so that $$(x_i, 1) \wedge (1, x_j) = (x_i, x_j) \in \pi_{ij}(S).$$ Now consider when $(x_i, 1) \notin \pi_{ij}(\uparrow s)$ or $(1, x_j) \notin \pi_{ij}(\uparrow s)$. WLOG assume that $(x_i, 1) \notin \pi_{ij}(\uparrow s)$. By Proposition \ref{lollipop2}, this implies that for all $y \in \uparrow s$, if $\pi_i(y) = x_i$, then $\pi_j(y) = x_j$. Since we have established that $\pi_i(\uparrow s) = \pi_i(S)$, we see that there exists $x \in S$ with $\pi_i(x) = x_i$. Furthermore, since $S \subseteq \uparrow s$ we see that $\pi_j(x) = x_j$ so that $(x_i, x_j) \in \pi_{ij}(S)$. \\

Hence, $\pi_{ij}(\uparrow s) \subseteq \pi_{ij}(S)$. The other subset inclusion follows from the fact that $S \subseteq \uparrow s$. This allows us to conclude that $S = \uparrow s$ using Bergman's Double Projection Theorem for $\HSL$, as stated in Theorem \ref{bergman_for_hsl}. This means that $S$ is a filter, and as such, $S$ is normal in $C$.

\end{proof}

It is shown in \cite{diego1966} that the variety of Heyting semilattices is locally finite. We now take advantage of this fact to prove that the axiom of normality of unions holds in $\ELHSL_3$.
\begin{thm}
$\ELHSL_3$ satisfies the axiom of normality of unions.
\end{thm}
\begin{proof}
Consider $C \in \ELHSL_3$ and let $A$ and $B$ be subalgebras of $C$ such that $A \vee B = C$. Let $S$ be a normal subalgebra in $A$ and $B$. Let $c \in C$ be such that $c \geq s$ for some $s \in S$. We will now show that $c \in S$. Since $A \vee B = C$, we have that $c = t(\alpha_1, \alpha_2, \ldots, \alpha_n)$ for some $n$-ary term $t$ and $\alpha_1, \alpha_2, \ldots, \alpha_n \in A \cup B$. Let $C^{\prime} = \langle \alpha_1, \alpha_2, \ldots, \alpha_n, s \rangle$ and define $A^{\prime} = A \cap C^{\prime}$, $B^{\prime} = B \cap C^{\prime}$ and $S^{\prime} = S \cap C^{\prime}$. It can be verified that $S^{\prime}$ is a normal subalgebra of $A^{\prime}$ and $B^{\prime}$. It can also be verified that $s \in S^{\prime}$ and $\alpha_1, \ldots, \alpha_n \in A^{\prime} \vee B^{\prime}$. Hence, $c \in A^{\prime} \vee B^{\prime}$. Since $\HSL$ is locally finite, $C^{\prime}$ is finite, and hence also $A^{\prime} \vee B^{\prime}$ is finite. We can conclude using Theorem \ref{normality_of_unions_finite} that $S^{\prime}$ is normal in $A^{\prime} \vee B^{\prime}$. Since $s \in S^{\prime}$ and $c \in A^{\prime} \vee B^{\prime}$, we can conclude that $c \in S^{\prime}$ as $S^{\prime}$ is upclosed in $A^{\prime} \vee B^{\prime}$. Now, $c \in S$ so that $S$ is upclosed in $C$ and using Lemma \ref{normal_characterisation}, $S$ is normal in $C$.
\end{proof}

This now allows us to conclude the following result using Proposition 5.1 in \cite{Gray2014Normalizers}.

\begin{thm}
$\ELHSL_3$ has normalizers.
\end{thm}

In fact, we can now characterise exactly which subvarieties of $\HSL$ will have normalizers.

\begin{thm}\label{largest_variety_with_normalizers}
$\ELHSL_3$ is the largest subvariety of Heyting semilattices with normalizers. That is, the only non-trivial subvarieties of $\HSL$ with normalizers are $\ELHSL_2$ and $\ELHSL_3$.
\end{thm}
\begin{proof}
Consider a subvariety $\mathcal{V}$ of $\HSL$ such that $\mathcal{V} \nsubseteq \ELHSL_3$.  Using Theorem \ref{subvarieties_elhsl_characterisation}, we can deduce that $\V \subseteq \ELHSL$ or $\mathcal{T} \in \V$. Theorem $\ref{subvarieties_elhsl_characterisation}$ also indicates that if $\V \subseteq \ELHSL$, then $\V = \ELHSL$ or $\V = \ELHSL_n$ for some $n \in \mathbb{N}^+$. Since we are assuming $\mathcal{V} \nsubseteq \ELHSL_3$, we can thus deduce that $\ELHSL_4 \subseteq \V$ or $\mathcal{T} \in \V$. That is, $\mathbf{C}_4 \in \V$ or $\mathcal{T} \in \V$. 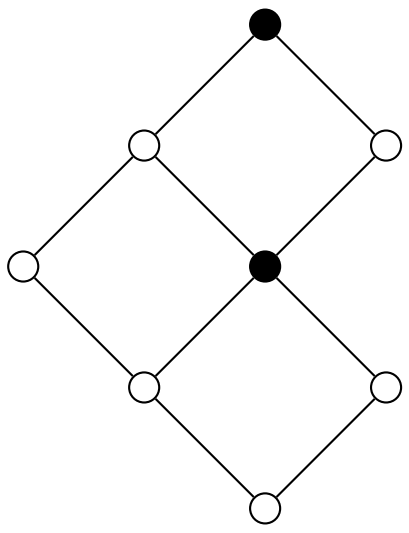
\begin{figure}[h!]
\centering
\begin{tikzpicture}[scale=0.8, every node/.style={circle, draw, fill=white, inner sep=2pt}]

  \node[fill=black] (1) at (0,2) {};
  \node (x) at (1,1) {};
  \node[fill=black] (c) at (0,0) {};
  \node (a) at (-2,0) {};
  \node (0) at (-1,-1) {};
  \node (mu) at (-1, 1) {};
  \node (y) at (1, -1) {};
  \node (z) at (0, -2) {};

  \node[below=1pt of 0, draw=none, fill=none] {};
  \node[right=2pt of mu, draw=none, fill=none] {};
  \node[above=2pt of 1, draw=none, fill=none] {};
  \node[left=2pt of a, draw=none, fill=none] {};
  \node[right=2pt of c, draw=none, fill=none] {};
  \node[right=1pt of y, draw=none, fill=none] {};
  \node[below=1pt of z, draw=none, fill=none] {};

  \draw (x) -- (1);
  \draw (x) -- (c);
  \draw (a) -- (0);
  \draw (0) -- (c);
  \draw (mu) -- (1);
  \draw (mu) -- (a);
  \draw (mu) -- (c);
  \draw (z) -- (y);
  \draw (z) -- (0);
  \draw (y) -- (c);
\end{tikzpicture}
\caption{A subalgebra of $\mathcal{T} \times \mathcal{T}$}
\label{figure: T_largest}
\end{figure}
\begin{figure}[h!]
\centering
\begin{tikzpicture}[scale=0.8, every node/.style={circle, draw, fill=white, inner sep=2pt}]

  \node[fill=black] (1) at (0,2) {};
  \node (x) at (1,1) {};
  \node[fill=black] (c) at (0,0) {};
  \node (a) at (-2,0) {};
  \node (0) at (-1,-1) {};
  \node (mu) at (-1, 1) {};
  \node (y) at (1, -1) {};
  \node (z) at (0, -2) {};
  \node (f) at (0, -4) {};
  \node (g) at (1, -3) {};
    \node (h) at (-1, -3) {};
    \node (g1) at (2, -2) {};
    \node (g2) at (3, -1) {};
    \node (h1) at (-2, -2) {};
    \node (h2) at (-3, -1) {};
    \node (b) at (2, 0) {};

  \node[below=1pt of 0, draw=none, fill=none] {};
  \node[right=2pt of mu, draw=none] {};
  \node[above=2pt of 1, draw=none, fill=none] {};
  \node[left=2pt of a, draw=none, fill=none] {};
  \node[right=2pt of c, draw=none, fill=none] {};
  \node[right=1pt of y, draw=none, fill=none] {};
  \node[below=1pt of z, draw=none, fill=none] {};

  \draw (x) -- (1);
  \draw (x) -- (c);
  \draw (a) -- (0);
  \draw (0) -- (c);
  \draw (mu) -- (1);
  \draw (mu) -- (a);
  \draw (mu) -- (c);
  \draw (z) -- (y);
  \draw (z) -- (0);
  \draw (y) -- (c);
  \draw (g) -- (g1);
  \draw (g1) -- (g2);
  \draw (g2) -- (b);
  \draw (h) -- (h1);
  \draw (h1) -- (h2);
  \draw (f) -- (g);
  \draw (f) -- (h);
  \draw (g) -- (z);
  \draw (h) -- (z);
  \draw (g1) -- (y);
  \draw (h1) -- (0);
  \draw (b) -- (y);
  \draw (h2) -- (a);
  \draw (b) -- (x);
\end{tikzpicture}
\caption{The algebra $\mathbf{C}_4 \times \mathbf{C}_4$}
\label{figure: C4_largest}
\end{figure}
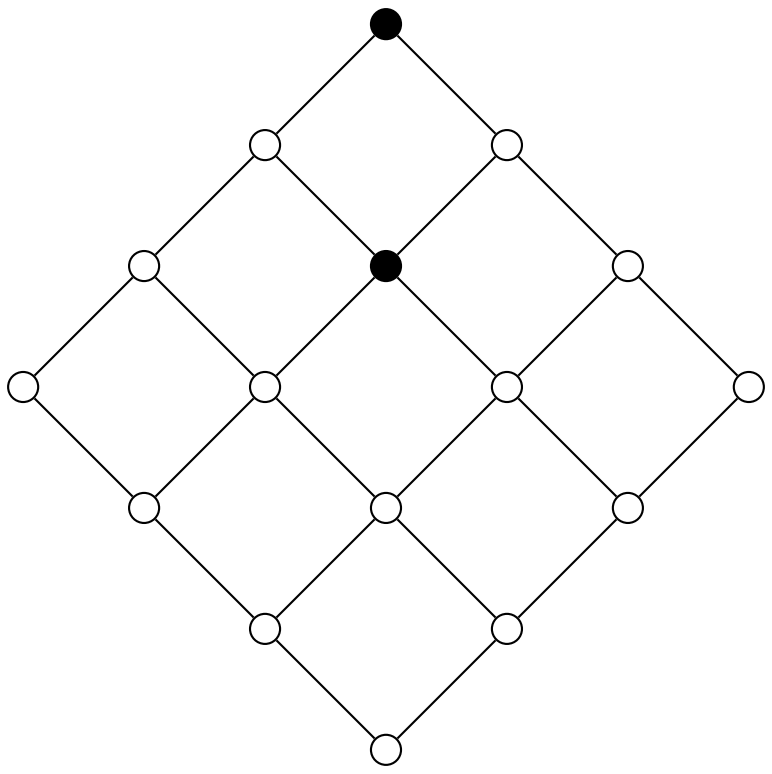
In the diagram in \textsc{figure \ref{figure: T_largest}}, the Heyting semilattice is a subalgebra of $\mathcal{T} \times \mathcal{T}$ and the subalgebra indicated with the black dots displays an example of a subalgebra which does not have a normalizer in the larger algebra. If $\mathcal{T} \in \V$, then it will also contain this Heyting semilattice as varieties are closed under products and subalgebras. Hence, if $\mathcal{T} \in \V$, $\V$ does not have normalizers. In the diagram in \textsc{figure \ref{figure: C4_largest}}, the Heyting semilattice displayed is the algebra $\mathbf{C}_4 \times \mathbf{C}_4$. This algebra is used in Theorem 9.1 of \cite{categorical_algebraic_gray_hoefnagel} to disprove the existence of normalizers in $\HSL$. We note that the same example also displays why normalizers do not exist in a subvariety $\V$ when $\mathbf{C}_4 \in \V$.

Hence, we have shown that if a subvariety $\V$ is not contained within $\ELHSL_3$, then it will not have normalizers. Hence, the only subvarieties of $\HSL$ with normalizers are those contained in $\ELHSL_3$. That is, the trivial variety, $\ELHSL_2$ and $\ELHSL_3$ are the only subvarieties of $\HSL$ with normalizers.

\end{proof}

We can recall that a semi-abelian category $\C$ is said to be action accessible if for each $X \in \C$ the category of split extensions with kernel $X$ has enough sub-terminal objects. This notion was first defined in \cite{bourn_janelidze_action_accessible_2009}, and in \cite{gray_normalizers_centralizers_actionaccessibility_2015} it is discussed how normalizers and action accessibility relate to each other. It is noted in Theorem 9.3 of \cite{categorical_algebraic_gray_hoefnagel} that the variety $\HSL$ is not action accessible, and the proof for this once again uses the same Heyting semilattice shown in \textsc{figure} \ref{figure: C4_largest}. In particular, Theorem 3.1 from \cite{gray_normalizers_centralizers_actionaccessibility_2015} informs us that a subvariety $\V$ of $\HSL$ will be action accessible if and only if for each normal monomorphism $\kappa: X \to A$, the normalizer of $\langle \kappa, \kappa \rangle$ exists. This allows us to characterise precisely which subvarieties of $\HSL$ are action accessible.

\begin{thm}
$\ELHSL_3$ is the largest subvariety of Heyting semilattices that is action accessible. That is, the only non-trivial action accessible subvarieties of $\HSL$ are $\ELHSL_2$ and $\ELHSL_3$.
\end{thm}
\begin{proof}
Using Theorem 3.1 in \cite{gray_normalizers_centralizers_actionaccessibility_2015}, we see that the existence of normalizers implies that a variety is action accessible. Hence, we can conclude that the variety $\ELHSL_3$ is action accessible. Similarly, the subvarieties contained in $\ELHSL_3$ are also action accessible.

As is done in the proof of Theorem \ref{largest_variety_with_normalizers}, we can note that if a subvariety $\V$ of $\HSL$ is not contained in $\ELHSL_3$, then we will have that $\mathbf{C}_4 \in \V$ or $\mathcal{T} \in \V$. If $\mathbf{C}_4 \in \V$ then using \textsc{figure} \ref{figure: C4_largest}, it can be deduced that $\V$ is not action accessible by using the same argument given in Theorem 9.3 in \cite{categorical_algebraic_gray_hoefnagel}.
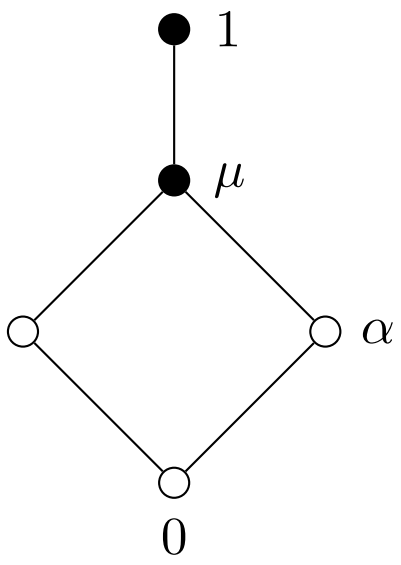
\begin{figure}[h!]
\centering
\begin{tikzpicture}[scale=1, every node/.style={circle, draw, fill=white, inner sep=2pt}]

  \node[fill=black] (1) at (0,2) [label=right:{$1$}] {};
  \node (c) at (1,0) [label=right:{$\alpha$}]{};
  \node (a) at (-1,0) {};
  \node (0) at (0,-1) [label=below:{$0$}] {};
  \node[fill=black] (mu) at (0, 1) [label=right:{$\mu$}] {};

  \draw (a) -- (0);
  \draw (0) -- (c);
  \draw (mu) -- (1);
  \draw (mu) -- (a);
  \draw (mu) -- (c);
\end{tikzpicture}
\caption{The algebra $\mathcal{T}$}
\label{figure: T_second}
\end{figure}

Let $\mu$ refer to the largest element in $\mathcal{T} \backslash \{1\}$ and let $\alpha$ refer to one of the elements of $\mathcal{T}$ that is covered by $\mu$. We can note that the subalgebra $\{(1, 1), (\mu, \mu)\}$ will not have a normalizer in $\mathcal{T}^2$. To see this, assume for contradiction that this subalgebra will have a normalizer in $\mathcal{T}^2$. Since the subalgebra $\{(1, 1), (\mu, \mu)\}$ is normal in the subalgebras $\{(1, 1), (\mu, \mu), (0, \alpha)\}$ and $\{(1, 1), (\mu, \mu), (0, 0)\}$, the normalizer of $\{(1, 1), (\mu, \mu)\}$ will contain the elements $(0, 0)$ and $(0, \alpha)$. Hence, the normalizer of this subalgebra will contain the element \[((0, \alpha) \to (0, 0)) \to (\mu, \mu) = (\mu, 1).\] However, this is a contradiction as we should have that $\{(1, 1), (\mu, \mu)\}$ is upclosed in its normalizer and $(\mu, \mu) \leq (\mu, 1)$. Hence, this subalgebra does not have a normalizer in $\mathcal{T}^2$. Using Theorem 3.1 from \cite{gray_normalizers_centralizers_actionaccessibility_2015}, we can deduce that $\V$ will not be action accessible if $\mathcal{T} \in \V$. 
\end{proof}

\begin{rem}
It is noted in \cite{bourn_janelidze_action_accessible_2009} that any action representable category is action accessible. Hence, it can be concluded that any subvariety of $\HSL$ that is not contained in $\ELHSL_3$ is not action representable.
\end{rem}

\subsection{A formula for the normalizer}
We now provide results to construct a formula for the normalizer of a subalgebra of a Heyting semilattice.

\begin{lem}\label{<S,x>lemma}
Let $X$ be a Heyting semilattice and $S$ a subalgebra of $X$. Let $x \in X$ be such that $$(S \to x) \to S \subseteq S.$$ Then we have that $$\left(s_0 \wedge (s_1 \to x) \wedge \cdots \wedge (s_n\to x)\right) \to S \subseteq S$$ for all $n \in \mathbb{N}^+, s_0, s_1, \ldots, s_n \in S$.
\end{lem}
\begin{proof}
We prove the statement using induction. First, consider when $n = 1$. We can then write $$(s_0 \wedge (s_1 \to x)) \to S = s_0 \to ((s_1 \to x) \to S) \subseteq S$$ since $(s_1 \to x) \to S \subseteq S$ by the lemma statement.\\

Assume the statement is true up till some $m \in \mathbb{N}^+$. Then we can write 
\begin{align*}
&\left(s_0 \wedge (s_1 \to x) \wedge \cdots \wedge (s_{m+1}\to x)\right) \to S \\
&= (s_{m+1} \to x) \to \big[\left(s_0 \wedge (s_1 \to x) \wedge \cdots \wedge (s_m\to x)\right) \to S\big]\\ 
&\subseteq (s_{m+1} \to x) \to S\\ 
&\subseteq S
\end{align*}
using our induction step and the lemma statement.

Hence, the statement holds for all $n \in \mathbb{N}$ and all $s_0, s_1, \ldots, s_n \in S$.
\end{proof}

\begin{lem}\label{<S,x>lemma_2}
Let $X$ be a Heyting semilattice and $S$ a subalgebra of $X$. Let $x \in X$ be such that $$(S \to x ) \to x \subseteq S \text{ and } (S \to x) \to S \subseteq S.$$ Then we have that $$\left(s_0 \wedge (s_1 \to x) \wedge \cdots \wedge (s_n\to x)\right) \to x \in S$$ for all $n \in \mathbb{N}^+, s_0, s_1, \ldots, s_n \in S$.
\end{lem}
\begin{proof}
We prove the statement using induction. First consider when $n = 1$. We can then write $$(s_0 \wedge (s_1 \to x)) \to x = s_0 \to ((s_1 \to x) \to x) \subseteq S$$ since $(s_1 \to x) \to x \in S$ by the lemma statement.\\

Assume the statement is true up till some $m \in \mathbb{N}^+$. Then we can write 
\begin{align*}
&\left(s_0 \wedge (s_1 \to x) \wedge \cdots \wedge (s_{m+1}\to x)\right) \to x \\
&= (s_{m+1} \to x) \to \big[\left(s_0 \wedge (s_1 \to x) \wedge \cdots \wedge (s_m\to x)\right) \to x\big]\\ 
&
\subseteq (s_{m+1} \to x) \to S\\ 
&\subseteq S
\end{align*}
using our induction step and the lemma statement.

Hence, the statement holds for all $n \in \mathbb{N}^+$ and all $s_0, s_1, \ldots, s_n \in S$.
\end{proof}

\begin{prop}\label{<S,x>}
Let $X$ be a Heyting semilattice and $S$ a subalgebra of $X$. Let $x \in X$ be such that $$(S \to x ) \to x \subseteq S \text{ and } (S \to x) \to S \subseteq S.$$
Then we have that $S$ is normal in $\langle S, x\rangle$.
\end{prop}
\begin{proof}
We will first first prove that for all  $y \in \langle S, x \rangle$, we have $y \in S$ or $y = s_0 \wedge (s_1 \to x) \wedge \cdots \wedge (s_n \to x)$ for some $n \in \mathbb{N}^+$, $s_0, s_1, \ldots, s_n \in S$.\\

Note that $$\langle S, x \rangle = \bigcup_{i=1}^\infty C_i$$ where $C_0 = S \cup \{x\}$ and $C_{i+1} = C_i \cup \{y\wedge z \mid y, z \in C_i\} \cup \{y \to z \mid y, z \in C_i\}$. \\

We see that the assertion holds for all $y \in C_0$. Assume that it holds for all $y \in C_m$ for some $m \in \mathbb{N}$. Consider $y, z \in C_m$ with $y = s_0 \wedge (s_1 \to x) \wedge \cdots \wedge (s_n \to x)$ and $z = t_0 \wedge (t_1 \to x) \wedge \cdots \wedge (t_N \to x)$ for some $n, N \in \mathbb{N}^+, s_0, s_1, \ldots, s_n, t_0, t_1, \ldots, t_N \in S$.\\

It can easily be checked that $s \wedge y$ and $s \wedge z$ should also be of this form for all $s \in S$. Furthermore, we have that $y \to S, z \to S \subseteq S$ by Lemma \ref{<S,x>lemma}. Furthermore, for $s \in S$, we can write
\begin{align*}
s \to y &= s \to \big[s_0 \wedge (s_1 \to x) \wedge \cdots \wedge (s_n \to x)\big]\\
&= (s \to s_0) \wedge (s \to (s_1 \to x)) \wedge \cdots \wedge (s \to (s_n \to x))\\
&= (s \to s_0) \wedge ((s \wedge s_1) \to x) \wedge \cdots \wedge ((s \wedge s_n) \to x)
\end{align*}
which is of the form described. Similarly, $s \to z$ will be of the form described.\\

It is easy to see that we will also have $y \wedge z$ in the form described. Now we can see that
\begin{align*}
y \to z &= y \to \big[t_0 \wedge (t_1 \to x) \wedge \cdots \wedge (t_N \to x)\big]\\
&= (y \to t_0) \wedge \Big(\bigwedge_{i=1}^N (y \to (t_i\to x)) \Big)
\end{align*}
and for all $i \in \{1, 2, \ldots, N\}$, we can write 
\begin{align*}
y \to (t_i \to x) &= \big[s_0 \wedge (s_1 \to x) \wedge \cdots \wedge (s_n \to x)\big] \to (t_i \to x)\\
&= \big[(t_i \wedge s_0) \wedge (s_1 \to x) \wedge \cdots \wedge (s_n \to x)\big] \to x
\end{align*}
which is contained in $S$ by Lemma \ref{<S,x>lemma_2}. Furthermore, we have $y \to t_0 \in S$ by Lemma \ref{<S,x>lemma} so that we can conclude that $y \to z \in S$.\\

Hence, by mathematical induction we have that for all $m \in \mathbb{N}$ and for all $ y \in C_m$,  $$y \in S \text{ or } y = s_0 \wedge (s_1 \to x) \wedge \cdots \wedge (s_n \to x)$$ for some $n \in \mathbb{N}$, $s_0, s_1, \ldots, s_n \in S$. This implies that the statement will also hold for all $y \in \langle S, x\rangle = \bigcup_{i=1}^{\infty}C_i$.\\

Now, to show that $S$ is a normal in $\langle S, x \rangle$, consider $s \in S$ and $y \in \langle S, x\rangle$ with $y \geq s$. Assume for contradiction that $y \notin S$. This implies that $y = s_0 \wedge (s_1 \to x) \wedge \cdots \wedge (s_n \to x)$ for some $n \in \mathbb{N}^+, s_0, s_1, \ldots, s_n \in S$. This implies that $y \to x \in S$ by Lemma \ref{<S,x>lemma_2}. Now we note that 
\begin{align*}
s \wedge (y \to x) &\leq y \wedge (y \to x) \\
&= y \wedge x \\
&\leq x
\end{align*}
so that $((s \wedge (y\to x)) \to x) \to x = x \in S$ by the proposition statement. Hence, $y \in \langle S, x \rangle = S$ which is a contradiction.
\end{proof}

\begin{thm}\label{normalizer_formula}
If the normalizer exists for a subalgebra $S$ in a given Heyting semilattice $X$, then the normalizer $N_X(S)$ is given by $$N_X(S) = \{x \in X \mid (S \to x) \to x \subseteq S \text{ and } (S \to x) \to S \subseteq S\}.$$
\end{thm}
\begin{proof}
Define $S^{\prime} = \{x \in X \mid (S \to x) \to x \subseteq S \text{ and } (S \to x) \to S \subseteq S\}$. Using Proposition \ref{<S,x>}, we have that $S$ is normal in $\langle S, x\rangle$ for all $x \in S^{\prime}$. This implies that $\langle S, x \rangle \subseteq N_X(S)$ for all $x \in S^{\prime}$. Hence, $S^{\prime} \subseteq N_X(S)$.\\

Recall that according to the identities for Heyting semilattices, we have that $a \to b \geq b$, and $(a \to b) \to b \geq a$ for all $a, b \in X$. Since $S \unlhd N_X(S)$, $S$ is upclosed in $N_X(S)$ and we have that for all $s_1, s_2 \in S$ and $x \in N_X(S)$, $$(s_1 \to x) \to x, (s_1 \to x) \to s_2 \in S.$$ This means that $(S \to x) \to x \subseteq S$ and $(S \to x) \to S \subseteq S$ for all $x \in N_X(S)$, so that $N_X(S) \subseteq S^{\prime}$.\\

This allows us to conclude that $N_X(S) = S^{\prime}$.

\end{proof}

One might wonder whether removing one of the subset inclusions in the above-mentioned formula for the normalizer might still produce a formula for the normalizer. However, the following examples show that removing one of the subset inclusions produces a subset of the algebra which is not the normalizer.

\begin{exms}
Let $S$ be as indicated in black on the left hand side of \textsc{figure \ref{figure: normalizer_doesnt_work}}, and let $S^{\prime}$ be as indicated in black on the right hand side of \textsc{figure \ref{figure: normalizer_doesnt_work}}. Then we note that we have $(S \to a) \to a \subseteq S$ and $(S^{\prime} \to b) \to S^{\prime} \subseteq S^{\prime}$. However, we see that $a \notin N_{(\mathbf{C}_3)^2}(S) = S$ and $b \notin N_{(\mathbf{C}_3)^2}(S^{\prime}) = S^{\prime}$.

\begin{figure}[h!]
\centering
\begin{tabular}{cc}
\begin{tikzpicture}[scale=1, every node/.style={circle, draw, inner sep=2pt}]
        \node (a00) at (0,0) {};
        \node[fill=black] (a10) at (1,1) {};
        \node (a20) at (2,2) {};
        
        \node[fill=orange] (a01) at (-1,1) [label=right:{$a$}]  {};
        \node (a11) at (0, 2) {};
        \node[fill=black] (a21) at (1,3) {};
        
        \node (a02) at (-2,2) [] {};
        \node (a12) at (-1,3) [] {};
        \node[fill=black] (a22) at (0,4) {};
        
        \draw (a00) -- (a10) -- (a20);
        \draw (a01) -- (a11) -- (a21);
        \draw (a02) -- (a12) -- (a22);
        \draw (a00) -- (a01) -- (a02);
        \draw (a10) -- (a11) -- (a12);
        \draw (a20) -- (a21) -- (a22);
    \end{tikzpicture}
&
    \begin{tikzpicture}[scale=1, every node/.style={circle, draw, inner sep=2pt}]
        \node[fill=black] (a00) at (0,0) {};
        \node (a10) at (1,1) {};
        \node (a20) at (2,2) {};
        
        \node (a01) at (-1,1) {};
        \node[fill=orange] (a11) at (0,2) [label=right:{$b$}] {};
        \node (a21) at (1,3) {};
        
        \node (a02) at (-2,2) [] {};
        \node (a12) at (-1,3) [] {};
        \node[fill=black] (a22) at (0,4) {};
        
        \draw (a00) -- (a10) -- (a20);
        \draw (a01) -- (a11) -- (a21);
        \draw (a02) -- (a12) -- (a22);
        \draw (a00) -- (a01) -- (a02);
        \draw (a10) -- (a11) -- (a12);
        \draw (a20) -- (a21) -- (a22);
    \end{tikzpicture}

    \end{tabular}
    \caption{Examples of subalgebras of $\mathbf{C}_3 \times \mathbf{C}_3$}
    \label{figure: normalizer_doesnt_work}
\end{figure}
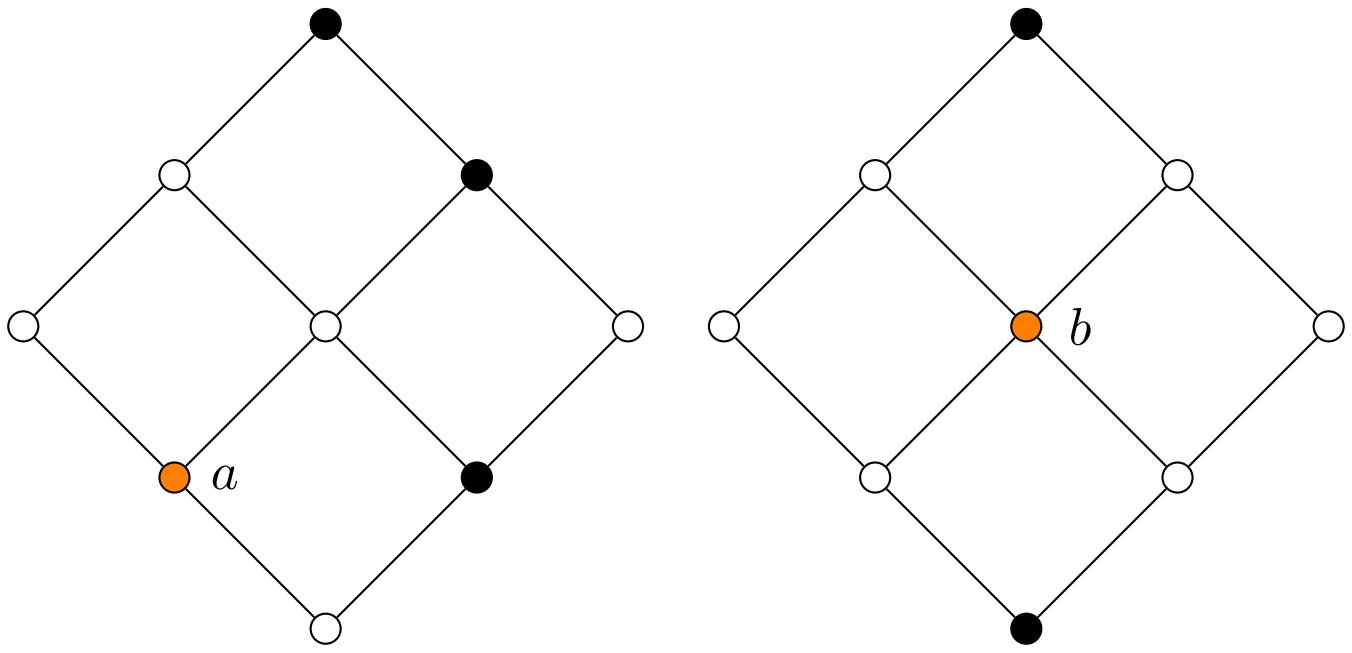
\end{exms}

It can however be noted that in the variety $\ELHSL$, we can simplify the formula for the normalizer (when it does exist). In fact, in the variety $\ELHSL_2$ we can simplify it even further such that the formula consists of only one subset inclusion.
\begin{thm}\label{elhsl_normalizer}
    Let $X \in \ELHSL$. If the normalizer exists for a subalgebra $S$ in $X$, then it is given by
    \begin{align*}N_X(S) &= \{x \in X \mid \text{for all } s\in S, (s \to x) \to x \in S \text{ and } (s \to x) \to s \in S\}\\
    &= \{x \in X \mid \text{for all } s\in S, (s \to x) \to x \in S \text{ and } (x \to s) \to s \in S\}.
    \end{align*}
\end{thm}
\begin{proof}
Let $N_1$ and $N_2$ be the sets
\[N_1 =  \{x \in X \mid \text{for all } s\in S, (s \to x) \to x \in S \text{ and } (s \to x) \to s \in S\}\]
\[N_2 = \{x \in X \mid \text{for all } s\in S, (s \to x) \to x \in S \text{ and } (x \to s) \to s \in S\}.\]

Consider $x \in N_2$. Let $s \in S$. It can be verified that
\[(s \to x) \to s = [(s \to x) \to x] \wedge [((x\to s)\to s) \to s].\] Now using the fact that $(s\to x) \to x, (x\to s) \to s, s \in S$, we can conclude that $(s \to x) \to s \in S$. Hence, $x \in N_1$ and $N_2 \subseteq N_1$.\\

Now consider $x \in N_1$. Let $d_1, d_2$ be the terms defined by
\[d_1(a, b) = (b\to a)\to b \text{ and } d_2(a, b) = (b\to a) \to a.\]
Let $s_1, s_2 \in S$. We are given that $d_1(x, s_1), d_2(x, s_1), d_1(x, s_2), d_2(x, s_2) \in S$. Then it can be checked that in $\ELHSL$ we have that $$[d_2(x, s_2) \to d_1(x, s_2)] \wedge [d_2(x, s_1) \vee s_2] = (s_1 \to x) \to s_2.$$ Hence, $(s_1 \to x) \to s_2 \in S$ and we can conclude that $(S \to x) \to S \subseteq S$. Hence, $x \in N_X(S)$ and $N_1 \subseteq N_X(S)$.\\

Let $x \in N_X(S)$ and $s \in S$. Then we will have that $(s \to x) \to x, (x \to s) \to s \geq s$ so that $(s \to x) \to x, (x \to s) \to s \in S$. This is as a result of the fact that $S$ is upclosed in $N_X(S)$. Hence, $x \in N_2$ so that we can conclude that $N_X(S) \subseteq N_2$.\\

Since we have now shown that $N_2 \subseteq N_1 \subseteq N_X(S) \subseteq N_2$, we can now conclude that $N_X(S) = N_1 = N_2$.
\end{proof}

The formula for the centralizer of a Heyting semilattice is given in \cite{categorical_algebraic_gray_hoefnagel}. This allows us to construct the following corollary.
\begin{cor}\label{elhsl3_normalizer}
Let $X \in \ELHSL_3$. Then the centralizer of a subalgebra $S$ in $X$ is given by
\begin{align*}
C_X(S) &= \{x \in X \mid \text{for all } s\in S, (s \to x) \to x = 1 \text{ and } (x \to s) \to s = 1\}\\
&= \{x \in X \mid \text{for all } s\in S, s \vee x = 1\}
\end{align*}
and the normalizer of a subalgebra $S$ in $X$ is given by
\[N_X(S) = \{x \in X \mid \text{for all } s\in S, (s \to x) \to x \in S \text{ and } (x \to s) \to s \in S\}.\]
\end{cor}
\begin{proof}
The formula for the normalizer is taken directly from Theorem \ref{elhsl_normalizer}. The formula for the centralizer is given in \cite{categorical_algebraic_gray_hoefnagel} as \[C_X(S) = \{x \in X \mid \text{for all } s\in S, s \to x = x \text{ and } x \to s = s\}.\] For any elements $a, b \in X$, we have that $a \to b \geq b$, so that $(a \to b) \to b = 1$ is equivalent to $a \to b = b$. Furthermore, in $\ELHSL$ we have that $a \vee b = ((a \to b) \to b) \wedge ((b \to a) \to a)$ so that $a \vee b = 1$ if and only if $(a \to b) \to b = 1$ and $(b \to a) \to a = 1$.
This allows us to deduce the formula for the centralizer stated in the corollary.
\end{proof}

In $EQHSL_2$ we have that a subalgebra $S$ of a Heyting semilattice $X$ is normal if and only if for all $x \in X$ and for all $s \in S$, we have $x \to s \in S$. The formula for the centralizer and normalizer can be further simplified in $\ELHSL_2$ as stated below.

\begin{cor}
Let $X \in \ELHSL_2$. Then the centralizer of a subalgebra $S$ in $X$ is given by
\begin{align*}
C_X(S) &= \{x \in X\mid \text{for all } s\in S, (s \to x) \to x = 1\}\\
&= \{x \in X \mid \text{for all } s\in S, x \to s = s\}\\
&= \{x \in X \mid \text{for all } s\in S, x \vee s = s\}
\end{align*}
and the normalizer of a subalgebra $S$ in $X$ is given by
\begin{align*}N_X(S) &= \{x \in X \mid (S \to x) \to x \subseteq S\}\\
&= \{x \in X \mid x \to S \subseteq S\}\\
&= \{x \in X \mid x \vee S \subseteq S\}.
\end{align*}
\end{cor}
\begin{proof}
This follows from the fact that we have 
$$(a \to b) \to b \approx (b \to a) \to a \approx a \vee b$$
in $\ELHSL_2$. Corollary \ref{elhsl3_normalizer} can then be used to deduce the above formulas.
\end{proof}

\noindent\textbf{Acknowledgements.} I would like to thank Dr M. Hoefnagel and Professor J. Gray for various insightful discussions on Heyting semilattices and for introducing me to various notions mentioned in this paper. 

\bibliographystyle{plainurl}
\bibliography{references}

\end{document}